\documentclass[twoside,11pt,reqno]{amsart}
\usepackage{amscd, bbm}
\usepackage{amssymb,mathabx}
\usepackage{todonotes}
\usepackage{mathrsfs,wasysym, tikz}
\usetikzlibrary{matrix, arrows}

\makeatletter

\usepackage[margin = 2cm]{geometry}

\@addtoreset{equation}{section}

\numberwithin{equation}{section} 
\newtheorem{Theorem}[equation]{Theorem}
\newtheorem*{Theorem*}{Theorem}
\newtheorem{Lemma}[equation]{Lemma} 
\newtheorem{Proposition}[equation]{Proposition} 
\newtheorem{Corollary}[equation]{Corollary} 

\theoremstyle{remark}
\newtheorem{Remark}[equation]{Remark} 

\newtheorem{Conjecture}[equation]{Conjecture} 

\newbox\squ  
\setbox\squ=\hbox{\vrule width.6pt
   \vbox{\hrule height.6pt width.4em\kern1ex
         \hrule height.6pt}%
   \vrule width.6pt}

\providecommand\ordinarycolon{:}
\newcommand{\coloneqq}{\mathrel{\mathop\ordinarycolon}\mathrel{\mkern-1.2mu}=}

\newcommand{\Hom}{\operatorname{Hom}}
\newcommand{\gr}{\operatorname{gr}}

\newcommand{\ad}{{\operatorname{ad}}}

\newcommand{\End}{{\operatorname{End}}}

    \newcommand{\newspan}{{\operatorname{span}}}

\newcommand{\Der}{{\operatorname{Der}}}

\newcommand{\Ker}{{\operatorname{Ker}}}

\newcommand{\Z}{{\mathbb Z}}
\newcommand{\N}{{\mathbb N}}

\newcommand{\kk}{{\mathbbm k}}

\newdimen\Hoogte    \Hoogte=10pt    
\newdimen\Breedte   \Breedte=10pt   
\newdimen\Dikte     \Dikte=0.5pt    

\newenvironment{Young}{\begingroup
       \def\vr{\vrule height0.8\Hoogte width\Dikte depth 0.2\Hoogte}
       \def\fbox##1{\vbox{\offinterlineskip
                    \hrule height\Dikte
                    \hbox to \Breedte{\vr\hfill##1\hfill\vr}
                    \hrule height\Dikte}}
       \vbox\bgroup \offinterlineskip \tabskip=-\Dikte \lineskip=-\Dikte
            \halign\bgroup &\fbox{##\unskip}\unskip  \crcr }
       {\egroup\egroup\endgroup}

\def\Diagram#1{\relax\ifmmode\vcenter{\,\begin{Young}#1\end{Young}\,}\else%
              $\vcenter{\,\begin{Young}#1\end{Young}\,}$\fi}

\usepackage{IEEEtrantools} 
\newcommand{\sindex}[3]{{(#1_{#2})^{#3}_{\vphantom{#2}}}} 
\usepackage{soul} 

\usepackage{mathtools}
\DeclarePairedDelimiter{\ceil}{\lceil}{\rceil}
\DeclarePairedDelimiter{\floor}{\lfloor}{\rfloor}
\newcommand*{\medcap}{\mathbin{\scalebox{1.4}{\ensuremath{\cap}}}}

\usepackage{etoolbox}
\makeatletter
\patchcmd{\@IEEEeqnarray}{\relax}{\relax\intertext@}{}{}
\makeatother
\newtheorem{Definition}[equation]{Definition}

\DeclarePairedDelimiter\abs{\lvert}{\rvert} 
\usepackage{bm}
\usepackage[bookmarksnumbered, colorlinks, plainpages=false]{hyperref}
\hypersetup{pdfborder=0 0 0}
\hypersetup{citecolor = blue}
\hypersetup{urlcolor = black}
\newcommand{\tsum}[2][]{{\textstyle\sum\limits^{#1}_{#2}}}
\newcommand{\tprod}[2][]{{\textstyle\prod\limits^{#1}_{#2}}}
\usepackage{enumitem}

\title[\boldmath The Noetherian Property for Enveloping Algebras in Positive Characteristic]{\boldmath The Noetherian Property for Enveloping Algebras \\ in Positive Characteristic}
\author{Joel Summerfield and Lewis Topley}

\begin{document}

\begin{abstract}
    The Sierra--Walton conjecture posits that if $L$ is a Lie algebra over a field of characteristic zero then the enveloping algebra $U(L)$ is Noetherian if and only if $L$ is finite-dimensional. The purpose of this article is to attack the conjecture over a field of positive characteristic. We demonstrate that the conjecture holds for graded Lie algebras whose homogeneous component of degree $0$ is finite-dimensional and which contain an $\N$-graded Lie subalgebra of non-zero polylogarithmic growth.
    In contrast to existing characteristic zero results, we do not have to assume that our Lie algebra is simple or perfect.
\end{abstract}

\maketitle

\section{Introduction}
When $L$ is a finite-dimensional Lie algebra over a field $\kk$, the Poincar\'{e}--Birkhoff--Witt theorem implies that the enveloping algebra $U(L)$ is Noetherian.
It is an old problem to decide whether an infinite-dimensional Lie algebra may admit a Noetherian enveloping algebra, although no examples are known.
Sierra and Walton demonstrated that (in characteristic zero) infinite dimensional, simple, graded Lie algebras of polynomial growth all admit non-Noetherian enveloping algebras, the most challenging
example being the Witt algebra, which they studied via methods in non-commutative geometry. This motivated the following, succinct conjecture.
\begin{Conjecture}\label{main} \cite[Conjecture~0.1]{SW}
Let $L$ be a Lie algebra over a field $\kk$ of characteristic zero. Then $U(L)$ is Noetherian if and only if $L$ is finite-dimensional.
\end{Conjecture}

In \cite[Corollary~5.7]{SW} they proved that Conjecture~\ref{main} holds for $\Z$-graded simple Lie algebras with polynomially bounded growth. In more recent developments, Andruskiewitsch and Mathieu proved that Conjecture~\ref{main} holds for all simple $\Z^n$-graded Lie algebras \cite{AM}, whilst in \cite{Ma2} Mathieu went on to classify the perfect, strictly weakly Noetherian $\Z^n$-graded Lie algebras, further strengthening the main result of \cite{SW}.

In the current article we consider Conjecture~\ref{main} when $\kk$ is a perfect field of positive characteristic. Henceforth, we fix the characteristic to be $p > 0$. Just as in characteristic zero, the challenge is to show that infinite-dimensional Lie algebras have non-Noetherian Lie algebras.

The motivating observation of the current work is that Conjecture~\ref{main} holds for restricted Lie algebras (see Proposition~\ref{restricted}). The proof is easy---it follows directly from the fact that when $L$ is restricted, $U(L)$ is a free module over its $p$-centre, which is an infinitely generated polynomial ring.

We extend this observation by identifying natural classes of infinite-dimensional Lie algebras for which $U(L)$ contains a large central subalgebra over which it is a free module of infinite rank. Motivated by the recent results of \cite{SW, AM, Ma2} we focus our attention on graded Lie algebras, although our methods are entirely different from preceding works. In fact, the basic premise of our approach is an extrapolation of the seminal 1954 paper of Zassenhaus \cite{Zas}.

In order to explain our main results, we shall introduce some terminology to describe the growth of Lie algebra gradings.
Suppose that $L = \bigoplus_{n \in \N} L_n$ is an $\N$-graded Lie algebra\footnote{We note that we do not require all the homogeneous pieces to be finite-dimensional.}, where $\N \coloneqq \Z_{\geq 0}$.
Then we say that $L$ has \emph{non-zero polylogarithmic growth} if there exist $m_1,m_2 \in \mathbb{R}_{>0}$ and $\mu \in \mathbb{R}_{\geq 0}$ such that \[ m_1\mkern1.5mu \bigl(\log(n)\bigr)^{\mu} \le \dim L_n \le m_2\mkern1.5mu \bigl(\log(n)\bigr)^{\mu} \text{ for all sufficiently large } n \in \N. \]
We note that this definition is independent of the choice of base $b > 1$ for the logarithm---for an explanation, see Lemma~\ref{Lemma Examples}(iv).
More generally, we say that $L$ has \emph{polylogarithmic growth} if either $L$ has non-zero polylogarithmic growth, or $\dim L_n = 0$ for all sufficiently large $n \in \N$.

The following is our first main result, see Theorem~\ref{Theorem Final}.

\begin{Theorem}\label{maintheorem for N}
    Suppose that $L = \bigoplus_{n \in \N} L_n$ is an $\N$-graded Lie algebra with polylogarithmic growth, and assume that $\dim L_0 < \infty$.
    Then $L$ is finite-dimensional if and only if $U(L)$ is Noetherian.
\end{Theorem}

The $\mu = 0$ case of Theorem~\ref{maintheorem for N} is worth highlighting, since it is transparent and concise.

\begin{Corollary}\label{Corollary Special Case of maintheorem for N}
    Suppose that $L = \bigoplus_{n\in \N} L_n$ is an $\N$-graded Lie algebra with $\dim L_0 < \infty$.
    Assume that there exists $d \in \N^+$ such that $1\le \dim L_n \le d$ for all sufficiently large $n \in \N$.
    Then $L$ is infinite-dimensional and $U(L)$ is non-Noetherian.
\end{Corollary}

We also generalise Theorem~\ref{maintheorem for N} for other types of grading.
Suppose that $\Gamma$ is a commutative monoid, and let $L = \bigoplus_{g \in \Gamma} L_g$ be a $\Gamma$-graded Lie algebra.
We say that the grading \emph{admits polylogarithmic growth} if there exists an injective monoid homomorphism $\psi \colon \N \rightarrow \Gamma$ such that the $\N$-graded Lie subalgebra $\bigoplus_{n \in \N} L_{\psi(n)}$ has non-zero polylogarithmic growth.

\begin{Theorem}\label{maintheorem}
    Suppose that $L = \bigoplus_{g \in \Gamma} L_g$ is a $\Gamma$-graded Lie algebra whose grading admits polylogarithmic growth, and assume that $\dim L_0 < \infty$.
    Then $L$ is infinite-dimensional and $U(L)$ is non-Noetherian.\\
\end{Theorem}

\begin{Remark} ~
\begin{enumerate}
    \item Note that the assumption on $L_0$ is inevitable---every Lie algebra admits a grading concentrated in degree 0.
    \item Although \cite[Corollary~5.7]{SW}, \cite[Theorem~1.3]{AM}, and \cite[Corollary~65]{Ma2} deal with Lie algebras with less restrictive assumptions on the grading, our result does not assume that $L$ is simple or perfect.
    \item The early work of Mathieu \cite{Ma} provided some of the foundation for the results of \cite{AM}. The notion of growth used therein is slightly different from that which we adopt in the present paper. We compare our notion of growth to that of Mathieu in \S\ref{S:Mathieu-equiv}, and obtain some results in the latter setting.
\end{enumerate}
\end{Remark}

The paper is organised as follows. In \S\ref{restrictedcase}, we give a brief recap of the theory of restricted Lie algebras and explain why Conjecture~\ref{main} holds in the restricted case. 
In \S\ref{specialsubs}, we describe a large Lie subalgebra of $U(L)$ first identified by Zassenhaus, as well as some
of its graded components in the case where $L$ is $\Z$-graded.
In \S\ref{zerogrowthsec}, we construct a large central subalgebra of the enveloping algebra of an $\N$-graded Lie algebra (under some hypotheses), which yields a sufficient criterion \eqref{Criterion} for showing that some infinite-dimensional Lie algebras have a non-Noetherian enveloping algebra.
In \S\ref{Section N-graded Lie algebras of Polylogarithmic Growth}, we apply the criterion \eqref{Criterion} to finitely generated $\N$-graded Lie algebras of finite type with polylogarithmic growth, allowing us to prove a weaker version of Theorem~\ref{maintheorem for N}.
In \S\ref{Gamma-gradings that admit Polylogarithmic Growth}, we generalise this result to gradings over any commutative monoid and establish both main theorems.
Finally, in \S\ref{S:Mathieu-equiv}, we consider an alternative equivalence relation on growth functions introduced by Mathieu, providing more examples of Lie algebras which satisfy the criterion \eqref{Criterion}, and thus also Conjecture~\ref{main}.

\subsection*{Notation}\label{Preliminaries and notation}

For any subset of real numbers $B \subseteq \mathbb{R}$ and any $a \in \mathbb{R}$, we define $B_{\geq a} \coloneqq \left\{ x \in B \mid x \geq a \right\}$, and analogously for other inequalities.
In particular, we define $\mathbb{N} \coloneqq \mathbb{Z}_{\geq 0}$ and $\mathbb{N}^+ \coloneqq \mathbb{Z}_{\geq 1}$.
For any $r \in \mathbb{R}$, we let $\ceil{r} \coloneqq \min\{ n \in \mathbb{Z} \mid n \geq r\}$ denote its \emph{ceiling}, and likewise let $\floor{r} \coloneqq \max\{ n \in \mathbb{Z} \mid n \leq r\}$ denote its \emph{floor}.

Fix a Lie algebra $L$ over $\kk$.
For each $k \in \mathbb{N}$, we let $\mathrm{F}_kU(L)$ denote the $k\textsuperscript{th}$-filtered piece of the universal enveloping algebra $U(L)$, which is spanned by all PBW-monomials of degree $\leq\!\!k$.
For each non-zero $Z \in U(L)$, we let $\deg(Z)$ denote its PBW\emph{-degree}, defined as the minimal $k \in \mathbb{N}$ such that $Z \in \mathrm{F}_kU(L)$.

Suppose that $\Gamma$ is a commutative monoid, with its operation written additively; 
for example, $\N^n$ or $\Z^n$, for any $n \in \N^+$.
Then $L$ is a $\Gamma$-\emph{graded Lie algebra} if it decomposes as a $\Gamma$-indexed direct sum of vector spaces $L = \bigoplus_{g \in \Gamma} L_g$, which is compatible with the Lie bracket on $L$: that is, $[L_g,L_h] \subseteq L_{g+h}$.
We note that we do not require the $\Gamma$-homogeneous pieces to be finite-dimensional.
An element $x \in L$ is said to be $\Gamma$-\emph{homogeneous} (\emph{of degree} $g$) if $x \in L_g$ for some $g \in \Gamma$.
We say that $L = \bigoplus_{g \in \Gamma} L_g$ is of \emph{finite type} if $\dim L_g < \infty$ for each $g \in \Gamma$.

Suppose that we equip $\Gamma$ with a total ordering, and that $L = \bigoplus_{g \in \Gamma} L_g$ is a $\Gamma$-graded Lie algebra.
Then, for each non-zero $x = \sum_{g \in \Gamma} x_g \in L$ (with $x_g \in L_g$), we let $\deg_{\Gamma}(x)$ denote the $\Gamma$-\emph{degree} of $x$, defined as the maximal $g \in \Gamma$ (with respect to the total ordering) such that $x_g \neq 0$.
The universal enveloping algebra $U(L)$ inherits a $\Gamma$-grading from $L = \bigoplus_{g \in \Gamma} L_g$ as follows: choose an ordered basis of $L$ consisting of $\Gamma$-homogeneous elements $\{x_i\}_{i \in I}$.
Then $U(L) = \bigoplus_{g \in \Gamma} U(L)_g$, where \begin{equation}\label{Induced grading on U(L)}
    U(L)_g = \newspan_{\kk} \bigl\{ x_{i_1}\cdots x_{i_r} \mid i_1 \leq \cdots \leq i_r \text{ and } \tsum[r]{k=1} \deg_{\Gamma}(x_{i_k}) = g \bigr\}.
\end{equation}
This $\Gamma$-grading is compatible with the associative algebra structure on $U(L)$; that is, $U(L)_g\mkern 1.5mu U(L)_h \subseteq U(L)_{g+h}$.
For each non-zero $Z = \sum_{g \in \Gamma} Z_g \in U(L)$ (with $Z_g \in U(L)_g$), we let $\deg_{\Gamma}(Z)$ denote the $\Gamma$-\emph{degree} of $Z$, defined as the maximal $g \in \Gamma$ (with respect to the total ordering) such that $Z_g \neq 0$.

\subsection*{Acknowledgements}
The authors thank Lauren Hazel for their diligent proofreading.
The first author also thanks the London Mathematical Society for their Early Career Fellowship which financially supported them during the writing of this paper. The second author is funded by the UKRI Future Leaders Fellowship grant number MR/Z000394/1.

\subsection*{AI Statement} AI was not used in the writing of this article, nor in the formulation of results or structuring of proofs.

\section{Motivation: The case of restricted Lie algebras}\label{restrictedcase}
The Noetherian property of rings is fundamental and ubiquitous, and so it is notable that there are very few techniques to demonstrate that it does not hold. In this article, we primarily use a single technique: we show that an enveloping algebra $U(L)$ is non-Noetherian by finding a non-Noetherian subalgebra over which $U(L)$ is a free module. This approach relies on the following basic result.
\begin{Lemma}\label{fflemma}
If $A\subseteq B$ are $\kk$-algebras with $B$ Noetherian and $B$ is a faithfully flat left \textup{(}resp. right\textup{)} $A$-module, then $A$ is left \textup{(}resp. right\textup{)} Noetherian.
\begin{proof}
Thanks to \cite[Ch. I, \S 3, No. 5, Proposition 8]{Bo}, the map $I \mapsto IB$ embeds the poset of ideals of $A$ into the poset of ideals of $B$.
\end{proof}
\end{Lemma}

The following corollary illustrates one way we can apply the previous lemma.

\begin{Corollary}\label{Corollary to fflemma}
    Suppose that $L_0 \subseteq L_1$ is a Lie subalgebra.
    If $U(L_0)$ is non-Noetherian, then so is $U(L_1)$.
\begin{proof}
    The PBW theorem implies that $U(L_1)$ is free, hence faithfully flat, as both a left and right $U(L_0)$-module. The corollary follows from the contrapositive of Lemma~\ref{fflemma}.
\end{proof}
\end{Corollary}

We also have the following consequence of the PBW theorem, which implies that Conjecture~\ref{main} holds for any Lie algebra which is not finitely generated.

\begin{Lemma}\label{Lemma not finitely generated}
    Suppose that $L$ is a Lie algebra which is not finitely generated.
    Then $U(L)$ is non-Noetherian.
\begin{proof}
    By assumption, there exists an infinite ascending strict chain of Lie subalgebras $L_0 \subsetneq L_1 \subsetneq \cdots \subseteq L$.
    Using the PBW theorem, this yields an infinite ascending strict chain of left ideals $U(L)L_0 \subsetneq U(L)L_1 \subsetneq \cdots \subseteq U(L)$, hence $U(L)$ is non-Noetherian.
\end{proof}
\end{Lemma}

The present work is motivated by the observation that the modular analogue of Conjecture~\ref{main} holds for restricted Lie algebras. We give a brief account of the theory, as many of the basic properties of restricted Lie algebras will be needed later.
First, we recall the following result, originally due to Jacobson.
\begin{Lemma}\label{jacobson} \cite[\S2.1]{FS}
Suppose that $R$ is an associative $\kk$-algebra and $x, y \in R$. Then
\begin{eqnarray}
\label{eq:binomialthm}
(x+y)^p = x^p + y^p + \sum_{j=1}^{p-1} s_j(x, y)
\end{eqnarray}
where $s_j(x, y)$ are Lie polynomials in $x,y$ determined by the following the equation, which should be interpreted in the polynomial ring $R[t]$ with coefficients in $R$\textup{:}
\begin{IEEEeqnarray*}{+C+x*}
    \ad(x \otimes t + y \otimes 1)^{p-1} (x\otimes 1) = \sum_{j=1}^{p-1} j s_j(x,y)\otimes t^{j-1}. & 
\end{IEEEeqnarray*}

In particular, if $S$ is a Lie subalgebra of $R$ when equipped with the commutator Lie bracket, then $s_j(x,y) \in S$ for all $x,y \in S$. $\hfill \qed$
\end{Lemma}

Recall that a restricted Lie algebra $L$ over $\kk$ comes equipped with a {\it $p$-mapping} $x \mapsto x^{[p]}$ which satisfies the following axioms, for $x,y \in L$:
\begin{enumerate}
    \item[(i)] $\ad(x^{[p]}) = \ad(x)^p$.
    \item[(ii)] $(x + y)^{[p]} - x^{[p]} - y^{[p]} = \sum_{i=0}^{p-1} s_i(x,y)$, where $s_i(x,y)$ are the Lie polynomials from Lemma~\ref{jacobson}.
\end{enumerate}
These axioms can be formulated via the map $\xi \colon x \mapsto x^p - x^{[p]}$, where we write $x^p$ for the $p\textsuperscript{th}$-power of $x \in L$ in $U(L)$; we have that $x\mapsto x^{[p]}$ is a $p$-mapping if and only if $\xi \colon L \rightarrow U(L)$ satisfies the following two properties:
\begin{enumerate}
\item{\it centrality}: the image of $\xi$ lies in the centre $Z(L)$ of $U(L)$;
\item{\it $p$-semilinearity}: $\xi(x + y) = \xi(x) + \xi(y)$ and $\xi(\lambda x) = \lambda^p \xi(x)$, for all $\lambda \in \kk$ and $x,y \in L$.
\end{enumerate}

The $p$-centre $Z_p(L)$ is defined as the unital subalgebra of $U(L)$ generated by $\xi(L)$. It follows from the PBW theorem that $Z_p(L)$ is a polynomial
algebra on $\dim(L)$ generators, and that $U(L)$ is a free left and right $Z_p(L)$-module---see the proof of \cite[Theorem 5.1.2]{FS}, for example.
\begin{Proposition}\label{restricted}
Let $L$ be a restricted Lie algebra. Then $U(L)$ is Noetherian if and only if $L$ is finite-dimensional.
\end{Proposition}
\begin{proof}
The $p$-centre $Z_p(L)$ is a polynomial algebra on infinitely many variables, hence non-Noetherian. Now $U(L)$ is a free, thus faithfully flat, $Z_p(L)$-module.
The proposition follows from Lemma~\ref{fflemma}. 
\end{proof}

\noindent The same proof generalises to prove the following result.
\begin{Lemma}\label{helpful}
Suppose that $U(L)$ contains a central subalgebra isomorphic to a polynomial algebra on infinitely many generators, over which $U(L)$ is free. Then $U(L)$ is non-Noetherian. $\hfill \qed$
\end{Lemma}
It is natural to try to use Lemma~\ref{helpful} to prove Conjecture~\ref{main} for infinite-dimensional non-restricted Lie algebras over $\kk$. However, this approach cannot work for all Lie algebras over $\kk$ since, for instance, the free Lie algebra on $n > 1$ generators has an enveloping algebra isomorphic to the free associative algebra on $n$ generators \cite[Pt. I, Ch. IV, Theorem 4.2]{Se} and the latter algebra has trivial centre. On the other hand, the free associative algebra often serves as the prototypical example of a non-Noetherian algebra.

\section{\texorpdfstring{A special Lie subalgebra of $U(L)$}{A special Lie subalgebra of U(L)}}\label{specialsubs}

Let $L$ be a Lie algebra over $\kk$ and choose $q\in \N$. If $x\in L$, then we write $x^q$ for its $q\textsuperscript{th}$-power in $U(L)$.
More generally, for any subspace $V \subseteq U(L)$, we write $V^q \coloneqq \{x^q \mid x\in V\}$. Note that $V^q$ is not a vector subspace in general.

Consider the subspace
\begin{equation}
    A \coloneqq L + \kk L^p + \kk L^{p^2} + \cdots \subseteq U(L).
\end{equation}
This definition first appeared in Zassenhaus's work \cite{Zas}, where it was denoted $L^*$. Since $\kk$ has characteristic $p > 0$, we have the identity $\ad(x)^{p^i} = \ad(x^{p^i})$ for $x \in L$, where $i \in \N$ and $\ad(x^{p^i})$ is the endomorphism of $U(L)$ given by $u \mapsto x^{p^i} u - u x^{p^i}$ for $u \in U(L)$.
\begin{Lemma}\label{Asubalg}
$A$ is a vector subspace of $U(L)$ satisfying $[A,A] \subseteq L$ and $A^p \subseteq A$.
\end{Lemma}
\begin{proof}
First, we observe that
\begin{eqnarray}
\label{Jacobson calc}
    [x^{p^i}, y^{p^j}] = \ad(x)^{p^i} y^{p^j} = \ad(x)^{p^i-1} [x, y^{p^j}] = -\ad(x)^{p^i-1} \ad(y)^{p^j}x \in L,
\end{eqnarray}
for any $x,y \in L$ and $i,j \in \N$. Using Lemma~\ref{jacobson}, \eqref{Jacobson calc} and an inductive argument, it is not hard to see that
$$\big(\sum_{i=0}^j \kk L^{p^i}\big)^p \subseteq \sum_{i=0}^{j+1} \kk L^{p^i},$$
and this completes the proof.
\end{proof}
\begin{Remark}
Zassenhaus observed in \cite{Zas} that every finite-dimensional modular Lie algebra has a central subalgebra isomorphic to a polynomial ring on $\dim(L)$ variables. The previous lemma illustrates how this subalgebra arises: when $L$ is finite-dimensional, the map $A \rightarrow \End_\kk(L);\, x \mapsto (y \mapsto [x, y])$ has an infinite-dimensional kernel which is central in $U(L)$, and generates a polynomial ring.
\end{Remark}

Now, suppose that $L = \bigoplus_{n \in \Z} L_n$ is a $\mathbb{Z}$-graded Lie algebra.
Recall from \eqref{Induced grading on U(L)} that this induces a $\mathbb{Z}$-grading on its universal enveloping algebra $U(L) = \bigoplus_{n \in \Z} U(L)_n$, and we let the Lie subalgebra $A$ inherit the $\mathbb{Z}$-grading from $U(L)$.
Of special interest to us are the graded pieces of $p\textsuperscript{th}$-power $\mathbb{Z}$-degree, which we denote by \[A_{k} \coloneqq \sum^{k}_{i=0} \sindex{L}{p^i}{p^{k-i}} = A \medcap U(L)_{p^k}, \] for $k \in \N$.
Since both $A$ and $U(L)_{p^k}$ are vector subspaces of $U(L)$, so is each $A_k$.

Recall that $\mathrm{F}_rU(L)$ denotes the $r\textsuperscript{th}$-filtered piece of the enveloping algebra $U(L)$, and define $\mathrm{F}_rA \coloneqq A \medcap \mathrm{F}_rU(L)$ as the corresponding subspace of $A$. 
Notice that $x^{p^j} \in \mathrm{F}_{p^j}A \setminus \mathrm{F}_{(p^j-1)}A$ whenever $x \in L \setminus 0$.
We also write $\mathrm{F}_rA_k \coloneqq A_k \medcap \mathrm{F}_rA = A_k \medcap \mathrm{F}_rU(L)$, and note that this is precisely the sum of $\sindex{L}{p^i}{p^{k-i}}$ indexed over $i \in \{0, \ldots, k\}$ satisfying $i \geq k - \log_p(r)$.
Therefore, for all $0 \leq m \leq k$, we have that \[\mathrm{F}_{(p^{m+1}-1)}A_k = \mathrm{F}_{p^m}A_k = \sum_{i=k-m}^k \sindex{L}{p^i}{p^{k-i}} = \sum_{j=0}^m \sindex{L}{p^{k-j}}{p^j}.\]

\begin{Proposition}\label{freshmanformula}
For each fixed $k \in \N$, we have the following\textup{:}
\begin{itemize}
    \item[$\mathrm{(1)}$] $\sindex{A}{k}{p^i} \subseteq A_{k + i}$, for all $i \in \N$\emph{;}
    \item[$\mathrm{(2)}$] $(X + Y)^{p^m} \equiv X^{p^m} + Y^{p^m} \mod \mathrm{F}_{p^{m-1}}A_k$, for all $0 < m \leq k$ and $X, Y \in L_{p^{k-m}}$.
\end{itemize}
\begin{proof}
Since $X^{p^i} = \bigl(X^{p^{i-1}}\bigr)^p$, the proof of (1) reduces to checking the case $i = 1$.
If $X \in A_k = A \medcap U(L)_{p^k}$, then Lemma~\ref{Asubalg} implies that $X^p \in A^p \subseteq A$.
Since the $\Z$-grading on $U(L)$ is compatible with the associative algebra structure, it follows that $X^p \in \sindex{U(L)}{p^k}{p} \subseteq U(L)_{p^{k+1}}$.
Therefore, $X^p \in A \medcap U(L)_{p^{k+1}} = A_{k+1}$, as required for (1).

The statement of (2) is vacuously true if $X = 0$ or $Y = 0$ or $X + Y = 0$, so assume that $X,Y \in L_{p^{k-m}} \setminus 0$ with $X + Y \neq 0$. Then we have that $(X + Y)^{p^m}\in \mathrm{F}_{p^m}A \setminus \mathrm{F}_{(p^m-1)}A$, and
$(X + Y)^{p^m} + \mathrm{F}_{(p^m-1)}U(L) = \bigl(X + Y + \mathrm{F}_0U(L)\bigr)^{p^m}$ as elements of $\gr U(L) \cong S(L)$. Since $S(L)$ is commutative, it follows from the binomial theorem that
$\bigl(X + Y + \mathrm{F}_0U(L)\bigr)^{p^m} = \bigl(X + \mathrm{F}_0U(L)\bigr)^{p^m} + \bigl(Y + \mathrm{F}_0U(L)\bigr)^{p^m}$ which in turn is equal to $X^{p^m} + Y^{p^m} + \mathrm{F}_{(p^m-1)}U(L)$. By part (1) of the current proposition, $X \in L_{p^{k-m}} \subseteq A_{k-m}$ implies that $X^{p^m} \in A_k$, and likewise for $Y$ and $X+Y$.
Therefore, we have that \[(X + Y)^{p^m} - X^{p^m} - Y^{p^m} \in A_{k} \medcap \mathrm{F}_{(p^m-1)}U(L) = \mathrm{F}_{p^{m-1}}A_k\] which completes the proof of part (2).
\end{proof}
\end{Proposition}

We can then use Proposition~\ref{freshmanformula} to construct a basis for each $A_k$ as follows.

\begin{Lemma}\label{Lemma Basis for Ak}
    For each $i \in \N$, choose a basis $\{X_{i;\mkern 1.5mu t} \mid t \in I_i\}$ for $L_{p^i}$.
    For each $k \in \N$ and $0 \leq m \leq k$, we have that $\bigcup_{j=0}^m \bigl\{ \sindex{X}{k-j;\mkern 1.5mu t}{p^j} \mid t \in I_{k-j} \bigr\}$ is a basis for $\mathrm{F}_{p^m}A_k$.
\begin{proof}
    We fix $k \in \N$, and proceed by induction on $0 \leq m \leq k$, with the $m = 0$ case being immediate.
    Let $1 \leq m \leq k$ and assume, for inductive hypothesis, that the result holds for $m-1$.
    We may write any $X \in L_{p^{k-m}}$ as $X = \sum_{t \in I_{k-m}} \alpha_t X_{k-m;\mkern 1.5mu t}$, where only finitely many $\alpha_t \in \kk$ are non-zero.
    Using Proposition~\ref{freshmanformula}(2), we have that $X^{p^m} \equiv \sum_{t \in I_{k-m}} {\alpha_t}^{p^{m}} \sindex{X}{k-m;\mkern 1.5mu t}{p^m} \mod \mathrm{F}_{p^{m-1}}A_k$.
    It follows from the inductive hypothesis that $\bigcup_{j=0}^m \bigl\{ \sindex{X}{k-j;\mkern 1.5mu t}{p^j} \mid t \in I_{k-j} \bigr\}$ is a spanning set for $\sindex{L}{p^{k-m}}{p^m} + \mathrm{F}_{p^{m-1}}A_k = \mathrm{F}_{p^m}A_k$, and it is linearly independent by the PBW Theorem.
\end{proof}
\end{Lemma}

In particular, since $\mathrm{F}_{p^k}A_k = A_k$, it follows from Lemma~\ref{Lemma Basis for Ak} that $\bigcup_{j=0}^k \bigl\{ \sindex{X}{k-j;\mkern 1.5mu t}{p^j} \mid t \in I_{k-j} \bigr\}$ is a basis for $A_k$.
This immediately proves the following corollary.

\begin{Corollary}\label{dimensionlem-corollary}
    If $L = \bigoplus_{n \in \Z} L_n$ is of finite type, then $\dim(A_k) = \sum_{j=0}^k \dim(L_{p^j})$, for each $k \in \N$. $\hfill \qed$
\end{Corollary}

\section{\texorpdfstring{Constructing a large central subalgebra of $U(L)$}{Constructing a large central subalgebra of U(L)}}\label{zerogrowthsec}

Now, suppose that $L = \bigoplus_{n \in \N} L_n$ is any $\N$-graded Lie algebra.
Since we can view $L$ as a $\Z$-graded Lie algebra with $L_{n} = 0$ for all $n \in \Z_{<0}$, we can define $A_k \coloneqq A \medcap U(L)_{p^k}$ as before, for each $k \in \N$.

Suppose that $Z \in A_m \setminus 0$, for some $m \in \N$, and observe that its PBW-degree is given by $\deg(Z) = p^{m-k}$ for some $0 \leq k \leq m$.
Therefore, there exists a unique $X \in L_{p^k}$ such that $X^{\deg(Z)}$ is the leading PBW-term of $Z$, meaning that $Z \equiv X^{\deg(Z)} \mod \mathrm{F}_{\deg(Z)-1}U(L)$.
We shall denote this $\sigma(Z) \coloneqq X$, and refer to it as the \emph{leading element} of $Z \in A_m \setminus 0$.
For consistency, we let $\sigma(0) \coloneqq 0 \in L$ be the \emph{leading element} of $0 \in A_m$.

\begin{Lemma}\label{Lemma Properties of Sequence}
    Suppose that $m \colon \N \rightarrow \N$ is any function.
    For each $n \in \N$, let $Z_n \in A_{m(n)}$ with corresponding leading element $X_n \coloneqq \sigma(Z_n)$.
    Assume that $\{ X_n \mid n \in \N \}$ is linearly independent in $L$.
    \begin{itemize}
        \item[$\mathrm{(i)}$] $\{ Z_n \mid n \in \N\}$ is algebraically independent in $U(L)$.
        \item[$\mathrm{(ii)}$] If $Z_n \in Z(U(L))$ for each $n \in \N$, then $U(L)$ is a free module over the unital subalgebra generated by $\{ Z_n \mid n \in \N\}$.
    \end{itemize}
\begin{proof}
    It follows from the assumption that $X_n \neq 0$ for each $n \in \N$, hence each $Z_n \neq 0$ has a well-defined PBW-degree $r(n) \coloneqq \deg(Z_n) \in \N$.
    Then $Z_n \equiv \sindex{X}{n}{r(n)} \mod \mathrm{F}_{r(n)-1}A$, for each $n \in \N$.

    Suppose, for a contradiction, that $\{ Z_n \mid n \in \N\}$ is not algebraically independent.
    Then there exists $t \in \N$ and a non-zero polynomial $f \in \kk[v_0, \ldots, v_t]$ such that $f(Z_0, \ldots, Z_t) = 0$.
    Define an $\N$-grading on $\kk[v_0, \ldots, v_t]$ via $\deg(v_j) \coloneqq r(j)$ for each $0 \leq j \leq t$.
    Let $d \coloneqq \deg(f)$, and write $f_{(d)} \neq 0$ for the homogeneous component of degree $d$.
    We then have that \[f(Z_0,\ldots,Z_t) \equiv f_{(d)}\bigl(\sindex{X}{0}{r(0)}, \ldots, \sindex{X}{t}{r(t)}\bigr) \mod \mathrm{F}_{d-1}U(L).\]
    Since the elements $X_0, \ldots, X_t$ are (by assumption) linearly independent in $L$, it follows from the PBW theorem that the elements $\sindex{X}{0}{r(0)}, \ldots, \sindex{X}{t}{r(t)}$ are algebraically independent in $S(L) = \gr U(L)$.
    However, $f_{(d)}\bigl(\sindex{X}{0}{r(0)}, \ldots, \sindex{X}{t}{r(t)}\bigr) = 0$ is a non-trivial algebraic relation inside $S(L)$, which is a contradiction from which (i) follows.

    Let $B \subseteq U(L)$ denote the unital subalgebra generated by $\{ Z_n \mid n \in \N \}$.
    By adjoining elements $\{ Y_j \mid j \in I \}$, we extend the linearly independent set $\{ X_n \mid n \in \N \}$ to a basis of $L$, where $I$ is an ordered indexing set disjoint from $\N$.
    Using the PBW theorem, we know that \[\bigl\{\tprod{n \in \N} \sindex{X}{n}{b_n} \tprod{i\in I} \sindex{Y}{i}{c_i} \mid b_n, c_i \in \N \text{ with only finitely many non-zero} \bigr\}\] is a $\kk$-basis for $U(L)$.
    Since $Z_n \in Z(U(L))$, it follows from a similar argument to the proof of \cite[Lemma~1.9.7]{FS} that \[\bigl\{\tprod{n \in \N}\sindex{Z}{n}{a_n} \tprod{n \in \N} \sindex{X}{n}{b_n} \tprod{i\in I} \sindex{Y}{i}{c_i} \mid a_n, b_n, c_i \in \N \colon b_n < r(n), \tsum{n \in \N}a_n r(n) + \tsum{n \in \N}b_n + \tsum{i \in I}c_i \leq t \bigr\}\] is a $\kk$-basis for $\mathrm{F}_t U(L)$, for each $t \in \N$.
    Therefore, \[\bigl\{\tprod{n \in \N} \sindex{X}{n}{b_n} \tprod{i\in I} \sindex{Y}{i}{c_i} \mid b_n, c_i \in \N \text{ with only finitely many non-zero, and } b_n < r(n) \bigr\}\] is a basis for $U(L)$ as a $B$-module, hence $U(L)$ is a free $B$-module.
\end{proof}
\end{Lemma}

Recall that a \emph{derivation} of $L$ is a $\kk$-linear map $\delta \colon L \rightarrow L$ such that $\delta\bigl([x,y]\bigr) = \bigl[\delta(x),y\bigr] + \bigl[x,\delta(y)\bigr]$, for all $x, y \in L$.
We write $\Der(L)$ for the $\kk$-vector space of all derivations of $L$, which becomes a Lie algebra when equipped with the composition commutator.
We say that a derivation $\delta \in \Der(L)$ is \emph{of homogeneous degree} $j \in \Z$ if $\delta(L_i) \subseteq L_{i+j}$, for all $i \in \N$.
If $\delta \neq 0$, then we denote this $\deg(\delta) = j$, and write $\Der_j(L) \coloneqq \{ \delta \in \Der(L) \mid \deg(\delta) = j \} \sqcup \{0\}$ for the corresponding subspace of $\Der(L)$.
We adapt \cite[Proposition 1.1]{Fa} for the $\N$-graded case to see that if $L$ is finitely generated, then $\Der(L) = \bigoplus_{j \in \N} \Der_j(L)$.
Moreover, each derivation $\delta \in \Der(L)$ is entirely determined by its restriction to a generating set of $L$. \\

Suppose now that $L = \bigoplus_{n \in \N}L_n$ is finitely generated of finite type.
Then there exists a minimal $s \in \N$ such that $L_{\leq s} \coloneqq \bigoplus_{i = 0}^s L_i$ generates $L$.
Since each $\delta \in \Der(L)$ is uniquely determined by its restriction to $L_{\leq s}$, the map $\delta \mapsto \bigl(\delta|_{L_0},\ldots,\delta|_{L_s}\bigr)$ is a $\kk$-linear injection $\Der(L) \rightarrow \bigoplus_{i=0}^s \Hom_{\kk}(L_i,L)$.
Moreover, for each $j \in \N$, this restricts to a $\kk$-linear injection $\Gamma_j \colon \Der_j(L) \rightarrow \bigoplus_{i=0}^s \Hom_{\kk}(L_i,L_{i+j})$.

Suppose that $Z \in A$ is arbitrary.
Using Lemma~\ref{Asubalg}, we know that $\ad(Z) \colon A \rightarrow L$, and thus restricts to a derivation $\varphi(Z) \coloneqq \ad(Z)|_L$ of $L$.
Moreover, if $Z \in A_m$ for some $m \in \N$, then the identity $\ad(x)^{p^j} = \ad(x^{p^j})$ implies that $\varphi(Z)(L_i) \subseteq L_{i+p^m}$, for each $i \in \N$.
Thus, each $Z \in A_m$ yields a derivation (of $L$) of homogeneous degree $p^m$, hence $\varphi|_{A_m} \colon A_m \rightarrow \Der_{p^m}(L)$ is a well-defined $\kk$-linear map.
For each $m \in \N$, we then define the composition \begin{IEEEeqnarray*}{RCCL}
    \ad_m \coloneqq \Gamma_{p^m} \circ \varphi|_{A_m} \colon & A_m & \rightarrow & \bigoplus_{i=0}^s \Hom_{\kk}(L_i,L_{i+p^m}) \\
    & Z & \mapsto & \bigl(\ad(Z)|_{L_0},\ldots,\ad(Z)|_{L_s}\bigr).
\end{IEEEeqnarray*}
This leads us to the following criterion, which we shall use to establish that certain enveloping algebras are non-Noetherian.

\begin{Definition}
    Assume that $L = \bigoplus_{i \in \N}L_i$ is a finitely generated $\N$-graded Lie algebra of finite type.
    Then we say that $L$ satisfies \eqref{Criterion} if \begin{equation}
        m \mapsto \dim\Ker(\ad_m) \text{ is unbounded}. \tag{${\color{red}\star}$} \label{Criterion}
    \end{equation}
\end{Definition}

Observe that, if $Z \in \ker(\ad_m)$, then the injectivity of $\Gamma_{p^m}$ implies that $\varphi(Z) = 0$.
In this case, $\ad(Z)$ restricts to the zero map $L \rightarrow L$, from which it follows that $\ker(\ad_m) \subseteq Z(U(L))$, for each $m \in \N$.

\begin{Proposition}\label{Main Proposition v2}
    Assume that $L = \bigoplus_{n \in \N}L_n$ is finitely generated of finite type, satisfying \eqref{Criterion}.
    Then $U(L)$ contains a sequence $(Z_n)_{n \in \N}$ of central algebraically independent elements, such that $U(L)$ is a free module over the unital subalgebra generated by $\{ Z_n \mid n \in \N\}$.
\begin{proof}
    As before, let $s \in \N$ be minimal such that $L_{\leq s} \coloneqq \bigoplus_{i = 0}^s L_i$ generates $L$.
    By Lemma~\ref{Lemma Properties of Sequence}, it suffices to find a function $m \colon \N \rightarrow \N$ and elements $Z_n \in Z(U(L)) \medcap A_{m(n)}$, for each $n \in \N$, whose leading elements $X_n \coloneqq \sigma(Z_n)$ form a linearly independent subset of $L$.
    We shall proceed by induction on $n \in \N$.
    Since \eqref{Criterion} states that $m \mapsto \dim\Ker(\ad_m)$ is unbounded, there exists $m(0) \in \N$ with $\dim \Ker(\ad_{m(0)}) \geq 1$, and we let $Z_0 \in \Ker(\ad_{m(0)}) \setminus 0$ be arbitrary.

    Fix $n \in \N^+$ and assume, for inductive hypothesis, that we have determined non-decreasing indices $0 \leq m(0) \leq \ldots \leq m(n-1)$ and elements $Z_i \in \Ker(\ad_{m(i)})$ -- for each $0 \leq i < n$ -- such that their corresponding leading elements $\{ X_i \coloneqq \sigma(Z_i) \mid 0 \leq i < n \}$ are linearly independent.
    For each $0 \leq i < n$, let $k(i) \in \N$ be such that $\deg_{\N}(X_i) = p^{k(i)}$, and recall that $\deg(Z_i) = p^{m(i)-k(i)}$.
    Since \eqref{Criterion} states that $m \mapsto \dim\Ker(\ad_m)$ is unbounded, we can fix $m(n) \geq m(n-1)$ such that $\dim \Ker(\ad_{m(n)}) > n$.
    For ease of notation, we shall employ the shorthand $\mathrm{K} \coloneqq \Ker(\ad_{m(n)})$.
    
    Suppose, for a contradiction, that there does not exist $Z_n \in \mathrm{K}$ such that $\bigl\{ X_0, \ldots, X_{n-1}, \sigma(Z_n)\bigr\}$ is linearly independent.
    Choose an arbitrary non-zero $Z \in \mathrm{K}$ and let $X \coloneqq \sigma(Z) \in L_{p^k}$, where $k \in \N$ is such that $\deg_{\N}(X) = p^k$.
    By assumption, there exist $\alpha_i \in \kk$ such that $X = \sum_{i = 0}^{n-1} \alpha_iX_i$.
    If we define $q \coloneqq p^{m(n)-k}$, then we have that \[ Z \equiv X^{q} \equiv \sum^{n-1}_{i = 0} (\alpha_iX_i)^{q} \mod \mathrm{F}_{(q-1)}A. \]
    Since $L_{p^k} \medcap \bigoplus_{j \in \N \setminus \{p^k\}} L_j = 0$ and $X_i \in L_{p^{k(i)}}$, for each $0 \leq i < n$, it follows that $k(i) = k$ whenever $\alpha_i \neq 0$.
    Therefore, we have that \[ (\alpha_iX_i)_{\vphantom{i}}^{q} \equiv \sindex{\alpha}{i}{m(n)-k(i)}\left(\sindex{X}{i}{p^{m(i)-k(i)}}\right)^{p^{m(n)-m(i)}} \equiv  \sindex{\alpha}{i}{m(n)-k(i)}\sindex{Z}{i}{p^{m(n)-m(i)}} \mod \mathrm{F}_{(q-1)}A, \] for each $0 \leq i < n$.
    It follows that $\eta(Z) \coloneqq Z - \sum_{i=0}^{n-1} \sindex{Z}{i}{p^{m(n)-m(i)}}$ is such that $Z - \eta(Z) \in V_{m(n)} \coloneqq \newspan\bigl\{ \sindex{Z}{i}{p^{m(n)-m(i)}} \bigm| 0 \leq i < n \bigr\}$ and $\eta(Z) \equiv 0 \mod \mathrm{F}_{(q-1)}A$.
    Using Proposition~\ref{freshmanformula}(1), we have that $V_{m(n)} \subseteq A_{m(n)}$, from which it follows that $V_{m(n)} \subseteq \mathrm{K}$.
    If we define $\eta(0) \coloneqq 0$, then we have a map $\eta \colon \mathrm{K} \rightarrow \mathrm{K}$ with the following two properties, for each $Z \in \mathrm{K} = \Ker(\ad_{m(n)})$:
    \begin{enumerate}
        \item{$Z-\eta(Z) \in V_{m(n)}$;}
        \item{either $\eta(Z) = 0$ or $\deg\bigl(\eta(Z)\bigr) < \deg(Z)$.}
    \end{enumerate}
    Since each non-zero $Z \in \mathrm{K}$ has $\deg(Z) \leq p^{m(n)}$, it follows that $\eta^{\mkern 1.5mu \circ \mkern 1.5mu m(n)} (Z) = 0$ for all $Z \in \mathrm{K}$, where $\eta ^{\mkern 1.5mu \circ \mkern 1.5mu k} \colon \mathrm{K} \rightarrow \mathrm{K}$ denotes the $k$-fold composition of $\eta$.
    Using downwards induction from $j = m(n)$ to $j = 0$, we then have that $\eta^{\mkern 1.5mu \circ \mkern 1.5mu j} (Z) \in V_{m(n)}$, for all $Z \in \mathrm{K}$ and $m(n) \geq j \geq 0$.
    Since $\eta^{\mkern 1.5mu \circ \mkern 1.5mu 0}(Z) = Z$, this proves that $\mathrm{K} \subseteq V_{m(n)}$.
    However, this contradicts $\dim \mathrm{K} > n \geq \dim V_{m(n)}$.
    Therefore, there exists $Z_n \in \mathrm{K} = \Ker(\ad_{m(n)})$ such that $\bigl\{ X_0, \ldots, X_{n-1}, \sigma(Z_n)\bigr\}$ is linearly independent.
    
    Consequently, there exists a non-decreasing map $m \colon \N \rightarrow \N$ and elements $Z_n \in \Ker(\ad_{m(n)})$, for each $n \in \N$, such that the corresponding leading elements $\{ X_n \coloneqq \sigma(Z_n) \mid n \in \N \}$ are linearly independent.
    Since we proved above that $\Ker(\ad_{m(n)}) \subseteq A_{m(n)} \medcap Z(U(L))$, this completes the proof.
\end{proof}
\end{Proposition}

\begin{Theorem}\label{Conclusion Result}
    Suppose that $L$ is a finitely generated $\N$-graded Lie algebra of finite type satisfying \eqref{Criterion}.
    Then $L$ is infinite-dimensional and $U(L)$ is non-Noetherian, hence \emph{Conjecture~\ref{main}} holds for $L$.
\begin{proof}
     Using Corollary~\ref{dimensionlem-corollary}, we know that $\dim L \geq \dim A_m \geq \dim\Ker(\ad_m)$ for each $m \in \N$, hence $L$ is infinite-dimensional.
     The result then follows from applying Proposition~\ref{Main Proposition v2} alongside Lemma~\ref{helpful}.
\end{proof}
\end{Theorem}

The following result provides two key examples of Theorem~\ref{Conclusion Result} being put into practice, the first of which proves a weaker version of Corollary~\ref{Corollary Special Case of maintheorem for N}.

\begin{Lemma}\label{Lemma Examples of Conjecture Holding}
    Assume that $L = \bigoplus_{n \in \N}L_n$ is finitely generated of finite type, satisfying one of the following\emph{:}
\begin{itemize}
    \item[$\mathrm{(1)}$] there exists $N \in \N$ and $d \in \N^+$ such that, for all $i > N$, we have that $1 \leq \dim (L_i) \leq d$\emph{;}
    \item[$\mathrm{(2)}$] $n \mapsto \dim(L_n)$ is bounded and $m \mapsto \dim(A_m)$ is unbounded.
\end{itemize}
    Then $L$ is infinite-dimensional and $U(L)$ is non-Noetherian, hence \emph{Conjecture~\ref{main}} holds for $L$.
\begin{proof}
    First, suppose that condition $(1)$ holds.
    For any $m \geq m_0 \coloneqq \ceil*{\log_p(N+1)} \in \N$, Corollary~\ref{dimensionlem-corollary} implies that $\dim(A_m) = \sum_{k=0}^m \dim(L_{p^k}) \geq \sum_{k=m_0}^m \dim(L_{p^k}) \geq m+1-m_0$.
    It follows that $m \mapsto \dim(A_m)$ is unbounded, whereas $n \mapsto \dim(L_n)$ is bounded by the maximum of $d$ and $\max\{ \dim(L_j) \mid 0 \leq j \leq N\}$.
    Therefore, condition $(1)$ implies condition $(2)$.
    
    So, suppose that condition $(2)$ holds.
    As before, let $s \in \N$ be minimal such that $\bigoplus_{i = 0}^s L_i$ generates $L$, and write $d(n) \coloneqq \dim(L_n)$ for each $n \in \N$.
    Since $\ad_m \colon A_m \rightarrow \bigoplus_{i=0}^s \Hom_{\kk}(L_i,L_{i+p^m})$, it follows from rank-nullity and Corollary~\ref{dimensionlem-corollary} that 
    \begin{IEEEeqnarray*}{RCL}
        \dim \Ker(\ad_m) & \geq & \dim(A_m) - \sum^{s}_{i=0} \dim\bigl(\Hom_{\kk}(L_i,L_{i+p^m})\bigr) \\
        & = & \sum^{m}_{j=0} d(p^j) - \sum^{s}_{i=0} d(i)d(i+p^m).
    \end{IEEEeqnarray*}
    Since condition $(2)$ holds, there exists $c \in \N^+$ such that $\dim(L_n) \leq c$ for all $n \in \N$, from which it follows that $\dim \Ker(\ad_m) \geq \dim(A_m) - (s+1)c^2$.
    Since $m \mapsto \dim(A_m)$ is unbounded, $m \mapsto \dim \Ker(\ad_m)$ must be likewise, hence $L$ satisfies \eqref{Criterion}.
    The result then follows from Theorem~\ref{Conclusion Result}.
\end{proof}
\end{Lemma}

\section{\texorpdfstring{$\N$-graded Lie algebras of Polylogarithmic Growth}{N-graded Lie algebras of Polylogarithmic Growth}}\label{Section N-graded Lie algebras of Polylogarithmic Growth}

Let $\Phi$ denote the set of all partially defined functions $\mathbb{R} \rightharpoonup \mathbb{R}$ whose domain includes $\N_{\geq a}$ for some $a \in \N$. 
For example: for any $b \in \mathbb{R}_{>1}$ and $\mu \in \mathbb{R}$, the function $f(x) \coloneqq \bigl(\log_b(x)\bigr)^\mu$ is well-defined for all $x > 1$, hence $f \in \Phi$.
In order to compare and describe the growths of different $\N$-graded Lie algebras, we introduce the following equivalence relation on $\Phi$.

\begin{Definition}\label{Definition asymp same order}
    We say that $f \in \Phi$ and $g \in \Phi$ are {\it asymptotically of the same order}, written $f \sim g$, if there exist $m_1,m_2 \in \mathbb{R}_{> 0}$ and $N \in \N$ such that\footnote{We note that such an $N$ must necessarily be large enough such that $\N_{\geq N}$ is contained in the domains of both $f$ and $g$.} \[ m_1\mkern1.5mu g(n) \leq f(n) \leq m_2\mkern1.5mu g(n), \text{ for all } n \geq N. \]
\end{Definition}

\begin{Remark}
    For those familiar with big $O$ notation, we provide the following comparison.
    Assume that $f,g \in \Phi$ satisfy $f(n), g(n) \geq 0$ for all sufficiently large $n \in \N^+$.
    Then $f \sim g$ if and only if both $f(n) = O\bigl(g(n)\bigr)$ as $n \to \infty$ and $g(n) = O\bigl(f(n)\bigr)$ as $n \to \infty$.
\end{Remark}

The following lemma provides some immediate examples of families of functions that are asymptotically of the same order.
The proof follows readily from the definitions and so shall be omitted.

\begin{Lemma}\label{Lemma Examples}
    Suppose that $f \in \Phi$, and let $c \in \mathbb{R}_{>0}$ be a positive constant.
    \begin{itemize}
        \item[$\mathrm{(i)}$] $f \sim 0$ if and only if there exists $N \in \N$ such that $f(n) = 0$, for all $n \geq N$.
        \item[$\mathrm{(ii)}$] $f \sim c$ if and only if there exist $N \in \N$ and $c_1,c_2 \in \mathbb{R}_{>0}$ such that $c_1 \leq f(n) \leq c_2$, for all $n \geq N$.
        \item[$\mathrm{(iii)}$] Assume that $f(n) \in \N$ for all sufficiently large $n \in \N$.
            Then $f \sim c$ if and only if there exist $N \in \N$ and $d \in \N^+$ such that $1 \leq f(n) \leq d$, for all $n \geq N$.
        \item[$\mathrm{(iv)}$] $\log_a(n) \sim \log_b(n)$, for any constants $a,b \in \mathbb{R}_{>1}$. $\hfill \qed$
    \end{itemize}
\end{Lemma}

We observe that (under its assumption) Lemma~\ref{Lemma Examples}(iii) is the same condition as in Lemma~\ref{Lemma Examples of Conjecture Holding}(1).
It follows from Lemma~\ref{Lemma Examples}(iv) that, for the remainder of the paper, we can write $\log(x)$ to mean $\log_p(x)$ without loss of generality, up to $\sim$.
We shall write $\log^\mu x$ as shorthand for $\bigl(\log(x)\bigr)^{\mu}$, for any $\mu \in \mathbb{R}$. \\

Following \cite{DP}, a (\emph{univariate}) \emph{signomial} is defined as a function $f \colon \mathbb{R}_{>0} \rightarrow \mathbb{R}$ of the form $f(x) = \sum_{i=1}^m c_ix^{\mu_i}$, for some $m \in \N$ and $c_i,\mu_i \in \mathbb{R}$.
We shall denote the set of all signomials by $\mathbb{S}[x]$, and observe that these form an $\mathbb{R}$-algebra.
All polynomials, Laurent polynomials, and Puiseux series (with finitely many terms) are signomials, once their domains are restricted to $\mathbb{R}_{>0}$.

Given a non-zero signomial $f(x) = \sum_{i=1}^m c_ix^{\mu_i} \in \mathbb{S}[x]$ with $\mu_1,...,\mu_m$ pairwise distinct, we define its \emph{order} as $\gamma(f) \coloneqq \max\left\{ \mu_i \mid c_i \neq 0 \right\}$.
We then refer to $c_{\gamma(f)} \in \mathbb{R}_{\neq 0}$ as the \emph{leading coefficient} of $f$, and $c_{\gamma(f)}x^{\gamma(f)}$ as the \emph{leading term} of $f$.
The following result is a generalisation of the fact that a polynomial behaves asymptotically like its leading term.

\begin{Lemma}\label{Lemma Asymptotic Behaviour of Signomials}
    Suppose that $f \in \mathbb{S}[x]$ is a non-zero signomial with leading term $ax^{\mu}$.
    Assume that the leading coefficient $a \in \mathbb{R}_{>0}$ is positive.
\begin{itemize}
    \item[$\mathrm{(i)}$] For any $0 < \varepsilon < 1$, there exists $M \in \mathbb{R}_{\geq 1}$ such that $(1-\varepsilon)ax^{\mu} \leq f(x) \leq (1+\varepsilon)ax^{\mu}$, for all $x \geq M$.
    \item[$\mathrm{(ii)}$] $f \sim n^{\mu}$.
\end{itemize}
    On the other hand, if the leading coefficient $a \in \mathbb{R}_{<0}$ is negative, then $f \sim -n^{\mu}$.
\begin{proof}
    Write $f(x) = ax^{\mu} + \sum_{i=1}^k b_i x^{\mu_i}$ for some $k \in \N$ and $b_i \in \mathbb{R}_{\neq 0}$, $\mu_i \in \mathbb{R}_{<\mu}$ for each $1 \leq i \leq k$.
    If $k = 0$, then (i) is vacuously true.
    Otherwise, let $b \coloneqq \max\limits_{1 \leq i \leq k}\bigl\{ \abs{b_i} \bigr\}$ and $\mu_0 \coloneqq \max\limits_{1 \leq i \leq k} \{\mu_i\} < \mu$.
    Observe that $x^{\mu_i} \leq x^{\mu_0}$, for all $x \geq 1$ and $1 \leq i \leq k$.
    Let $M({\varepsilon}) \coloneqq \max\bigl\{ (\tfrac{b k}{\varepsilon a})^{\frac{1}{\mu-\mu_0}}, 1\bigr\} \in \mathbb{R}_{\geq 1}$, and observe that $x^{\mu_0} \leq \tfrac{\varepsilon a}{bk} x^\mu$, for all $x \geq M({\varepsilon})$.
    Therefore, for any $x \geq M({\varepsilon})$, we have that \[ \abs{f(x) - ax^{\mu}} = \abs*{ \tsum[k]{i=1} b_ix^{\mu_i} } \leq \tsum[k]{i=1} \abs{b_i}x^{\mu_i} \leq \tsum[k]{i=1} b x^{\mu_0} \leq k b \frac{\varepsilon a}{bk} x^\mu = \varepsilon a x^\mu, \] from which it follows that $(1-\varepsilon)ax^{\mu} \leq f(x) \leq (1+\varepsilon)ax^{\mu}$, as required for (i).
    
    For (ii), if $k = 0$, then $m_1 = m_2 = a$ and $N = 1$ are such that $m_1n^{\mu} \leq f(n) \leq m_2n^{\mu}$, for all $n \geq N$.
    Otherwise, let $m_1 \coloneqq \tfrac{a}{2}$, $m_2 \coloneqq \tfrac{3a}{2}$, and $N \coloneqq \ceil*{M({\tfrac{1}{2}})} = \ceil*{(\frac{2bk}{a})^{\frac{1}{\mu-\mu_0}}}$.
    Then it follows from (i) that $m_1n^{\mu} \leq f(n) \leq m_2n^{\mu}$, for all $n \geq N$, which proves (ii).
    The final observation follows immediately from applying (ii) to the signomial $-f \in \mathbb{S}[x]$.
\end{proof}
\end{Lemma}

We also have the following result which will be used later in the proof of Theorem~\ref{Theorem Polylogarithmic Growth implies Conjecture}.
Similarly to Lemma~\ref{Lemma Asymptotic Behaviour of Signomials}, it generalises a known result about polynomials.

\begin{Lemma}\label{Lemma Bound on x+1}
    For any $0 < \varepsilon < 1$ and $\mu \in \mathbb{R}$, there exists $M \in \mathbb{R}_{\geq0}$ such that $(1-\varepsilon)x^{\mu} < (x+1)^\mu < (1+\varepsilon)x^\mu$, for all $x > M$.
\begin{proof}
    First, suppose that $\mu > 0$, and let $M \coloneqq \max\Bigl\{ \bigl((1+\varepsilon)^{\mu^{-1}}-1\bigr)^{-1}, \bigl(1-(1-\varepsilon)^{\mu^{-1}}\bigr)^{-1} \Bigr\}$.
    Then, for any $x > M$, we have that $(1-\varepsilon)^{\mu^{-1}}x < x+1 < (1+\varepsilon)^{\mu^{-1}}x$, and thus $(1-\varepsilon)x^{\mu} < (x+1)^\mu < (1+\varepsilon)x^\mu$.

    If $\mu < 0$ instead, then let $M \coloneqq \max\Bigl\{ \bigl((1-\varepsilon)^{\mu^{-1}}-1\bigr)^{-1}, \bigl(1-(1+\varepsilon)^{\mu^{-1}}\bigr)^{-1} \Bigr\}$.
    Then, for any $x > M$, we have that $(1+\varepsilon)^{\mu^{-1}}x < x+1 < (1-\varepsilon)^{\mu^{-1}}x$, and thus $(1-\varepsilon)x^{\mu} < (x+1)^\mu < (1+\varepsilon)x^\mu$.

    Finally, if $\mu = 0$, then $M = 0$ vacuously satisfies the requirement.
\end{proof}
\end{Lemma}

We define a \emph{polylogarithmic function} as a signomial in $\log(x)$, whose domain is restricted to $\mathbb{R}_{>1}$; that is, a function of the form $f \circ \log(x) = \sum_{i=1}^m c_i\log^{\mu_i}x \in \mathbb{S}[\log(x)]$ for some $f = \sum_{i=1}^m c_ix^{\mu_i} \in \mathbb{S}[x]$.
We note that this generalises the common terminology of polylogarithmic functions (see \cite{Bl} for example) to allow for non-negative real exponents.
The following result shows that a polylogarithmic function also behaves asymptotically like its leading term.

\begin{Corollary}\label{Corollary Asymptotic Behaviour of Siglogarithmic Functions}
    Suppose that $f \in \mathbb{S}[x]$ is a non-zero signomial with leading term $ax^{\mu}$.
    Assume that the leading coefficient $a \in \mathbb{R}_{>0}$ is positive.
\begin{itemize}
    \item[$\mathrm{(i)}$] For any $0 < \varepsilon < 1$, there exists $M \in \mathbb{R}_{>1}$ such that, for all $x \geq M$, \[ (1-\varepsilon)a\log^{\mu}x \leq f \circ \log(x) \leq (1+\varepsilon)a\log^{\mu}x. \]
    \item[$\mathrm{(ii)}$] $f\circ \log \sim \log^{\mu}$.
\end{itemize}
    On the other hand, if the leading coefficient $a \in \mathbb{R}_{<0}$ is negative, then $f \circ \log \sim -\log^{\mu}$.
\begin{proof}
    Using Lemma~\ref{Lemma Asymptotic Behaviour of Signomials}(i), there exists $M_0 \in \mathbb{R}_{> 0}$ such that $(1-\varepsilon)ay^{\mu} \leq f(y) \leq (1+\varepsilon)ay^{\mu}$, for all $y \geq M_0$.
    Then $M \coloneqq p^{M_0} \in \mathbb{R}_{>1}$ is such that $(1-\varepsilon)a\log^{\mu}x \leq f \circ \log(x) \leq (1+\varepsilon)a\log^{\mu}x$, for all $x \geq M$, as required for (i).
    Part (ii) follows from (i) in the same manner that Lemma~\ref{Lemma Asymptotic Behaviour of Signomials}(ii) followed from Lemma~\ref{Lemma Asymptotic Behaviour of Signomials}(i).
    Likewise, the final observation again follows immediately from applying (ii) to the signomial $-f \in \mathbb{S}[x]$.
\end{proof}
\end{Corollary}

Suppose that $L = \bigoplus_{n \in \N}L_n$ is an $\N$-graded Lie algebra.
We say $L$ has \emph{polylogarithmic growth} if the map $d \colon n \mapsto \dim(L_n)$ is an element of $\Phi$ and is asymptotically of the same order as a polylogarithmic function.
Observe that this implies that $\dim L_n < \infty$ for all sufficiently large $n \in \N$.
However, it is possible to have $\dim L_n = \infty$ for finitely many $n$, hence $L$ is not necessarily of finite type.

\begin{Proposition}\label{Proposition two types of polylogarithmic growth}
    Suppose that $L = \bigoplus_{n \in \N}L_n$ has polylogarithmic growth, and consider the map $d \colon n \mapsto \dim(L_n)$.
    Then exactly one of the following cases holds\textup{:}
    \begin{itemize}
        \item[$\mathrm{(1)}$] $d \sim 0$\textup{;}
        \item[$\mathrm{(2)}$] $d \sim \log^\mu$ for some $\mu \in \mathbb{R}_{\geq 0}$.
    \end{itemize}
    Moreover, if we assume that $L$ is of finite type, then $L$ is finite-dimensional if and only if $d \sim 0$.
\begin{proof}
    By definition, there exists a signomial function $f \in \mathbb{S}[x]$ such that $d \sim f \circ \log$.
    If $f = 0$, then $d \sim 0$.
    Otherwise, let $ax^{\mu}$ be the leading term of $f$ and write $f(x) = ax^{\mu} + \sum_{i=1}^k b_i x^{\mu_i}$ for some $k \in \N$ and $b_i \in \mathbb{R}_{\neq 0}$, $\mu_i \in \mathbb{R}_{<\mu}$ for each $1 \leq i \leq k$.

    Suppose, for contradiction, that $a < 0$.
    Then Corollary~\ref{Corollary Asymptotic Behaviour of Siglogarithmic Functions} implies that $d \sim -\log^{\mu}$, hence there exists $m \in \mathbb{R}_{>0}$ and $N \in \N_{\geq 2}$ such that $d(n) \leq -m \log^{\mu} n$, for all $n \geq N$.
    Since $\log^{\mu} n > 0$ for all $n \in \N_{\geq 2}$, it follows that $d(n) < 0$ for all $n \geq N$.
    However, this contradicts the fact that $d(n) \geq 0$ for all $n \in \N$.
    
    Therefore, $a \in \mathbb{R}_{>0}$, so Corollary~\ref{Corollary Asymptotic Behaviour of Siglogarithmic Functions} implies that $d \sim \log^{\mu}$.
    
    Now suppose, for a contradiction, that $\mu < 0$.
    Then there exist $m_1,m_2 \in \mathbb{R}_{>0}$ and $N \in \N_{\geq 2}$ such that $m_1 \log^{\mu} n \leq d(n) \leq m_2 \log^{\mu} n$ for all $n \geq N$. Since $m_2 \log^\mu n \to 0$ as $n \to \infty$ we see that $0 < d(n) < 1$ for $n$ sufficiently large, contradicting $d(n) \in \N \sqcup \{\infty\}$ for all $n \in \N$. This implies that $\mu \ge 0$, proving the first part of the proposition.
    
    Now, assume that $L$ is of finite type.
    If $d \sim 0$, then Lemma~\ref{Lemma Examples}(i) implies that $\dim(L_n) = 0$ for all sufficiently large $n \in \N$, from which it follows that $L$ is finite-dimensional.
    Otherwise, $d \sim \log^{\mu}$ for some $\mu \in \mathbb{R}_{\geq 0}$, so there exist $m \in \mathbb{R}_{>0}$ and $N \in \N_{\geq 2}$ such that $0 < m \log^{\mu} n \leq d(n)$ for all $n \geq N$.
    Since $d(n) \in \N$ for all $n \in \N$, this forces $d(n) \geq 1$ for all $n \geq N$, from which it is clear that $\dim L = \infty$.
\end{proof}
\end{Proposition}

This leads us to refine our definition as follows.
We say that an $\N$-graded Lie algebra $L = \bigoplus_{n \in \N} L_n$ has \emph{non-zero polylogarithmic growth} if the map $d \colon n \mapsto \dim(L_n)$ is an element of $\Phi$ and satisfies $d \sim \log^{\mu}$ for some $\mu \in \mathbb{R}_{\geq 0}$.
We shall now prove that finitely generated $\N$-graded Lie algebras of finite type with polylogarithmic growth satisfy Conjecture~\ref{main}.

\begin{Theorem}\label{Theorem Polylogarithmic Growth implies Conjecture}
    Assume that $L = \bigoplus_{n \in \N}L_n$ is a finitely generated $\N$-graded Lie algebra of finite type which has polylogarithmic growth.
    Then either $L$ is finite-dimensional, or $L$ satisfies \eqref{Criterion}.
    
    Therefore, $L$ is finite-dimensional if and only if $U(L)$ is Noetherian, hence \emph{Conjecture~\ref{main}} holds for $L$.
\begin{proof}
    If $L$ is finite-dimensional, then the PBW theorem implies that $U(L)$ is Noetherian, and hence Conjecture~\ref{main} holds for $L$.
    Otherwise, Proposition~\ref{Proposition two types of polylogarithmic growth} implies that $d \sim \log^\mu$ for some $\mu \in \mathbb{R}_{\geq 0}$, where $d \colon \N \rightarrow \N$ is defined via $d(n) \coloneqq \dim(L_n)$.

    As before, let $s \in \N$ be minimal such that $\bigoplus_{i = 0}^s L_i$ generates $L$, and define $\lambda \coloneqq \max\{d(i) \mid 0 \leq i \leq s\} \in \N^+$.
    Then the proof of Lemma~\ref{Lemma Examples of Conjecture Holding} shows that $\dim \Ker(\ad_n) \geq f(n) \coloneqq \sum_{k=0}^n d(p^k) - \lambda\sum_{i=0}^s d(p^n+i)$, for all $n \in \N$.
    Since $d \sim \log^{\mu}$, there exist $m_1,m_2 \in \mathbb{R}_{>0}$ and $N \in \N_{\geq 2}$ such that $m_1\log^\mu n \leq d(n) \leq m_2\log^\mu n$, for all $n \geq N$.

    Let $n_0 \coloneqq \floor{\log N} \in \N$, and observe that $p^{n_0} \leq N < p^{n_0+1}$.
    Let $N_0 \coloneqq \max\bigl\{\ceil{\log (N+1)}, \ceil{\log(s+1)}\bigr\} \in \N$.
    By construction, if $n \geq N_0$, then $p^{n_0} \leq N < p^{n_0+1} \leq p^n \leq p^n + s \leq p^{n+1}$.
    Therefore, for all $n \geq N_0$, we have that \begin{IEEEeqnarray*}{RCL}
        f(n) & = & \sum_{k=0}^n d(p^k) - \lambda\sum_{i=0}^s d(p^n+i) \\
        & = & \sum_{k=0}^{n_0} d(p^k) + \sum_{k=n_0+1}^n d(p^k) - \lambda\sum_{i=0}^s d(p^n+i) \\
        & \geq & \sum_{k=0}^{n_0} d(p^k) + \sum_{k=n_0+1}^n m_1\bigl(\log(p^k)\bigr)^\mu - \lambda\sum_{i=0}^s m_2\bigl(\log(p^n+i)\bigr)^\mu \\
        & \geq & \sum_{k=0}^{n_0} d(p^k) + m_1\sum_{k=n_0+1}^n k^\mu - \lambda\mkern1.5mu m_2\sum_{i=0}^s \bigl(\log(p^{n+1})\bigr)^\mu \\
        & = & \sum_{k=0}^{n_0} d(p^k) + m_1\sum_{k=0}^n k^\mu - m_1\sum_{k=0}^{n_0} k^\mu - \lambda\mkern1.5mu m_2(s+1)(n+1)^\mu. \\
    \end{IEEEeqnarray*}
    For all $x \in \mathbb{R}_{>0}$, we have that $x^\mu \leq \ceil{x}^\mu$, and thus \[\frac{1}{\mu+1}n^{\mu+1} = \int_0^n x^\mu \mathrm{d}x \leq \int_0^n \ceil{x}^\mu \mathrm{d}x = \sum_{k=1}^n k^\mu \leq \sum_{k=0}^n k^\mu.\]
    Therefore, for all $n \geq N_0$, we have that \[ \dim \Ker(\ad_n) \geq f(n) \geq \frac{m_1}{\mu+1} n^{\mu+1} - \lambda\mkern1.5mu m_2(s+1)(n+1)^\mu + \sum_{k=0}^{n_0} d(p^k) - m_1\sum_{k=0}^{n_0} k^\mu.\]
    
    We can then use Lemma~\ref{Lemma Bound on x+1} to show that there exists $N_1 \in \N$ such that $(n+1)^{\mu} \leq \tfrac{3}{2} n^{\mu}$, for all $n \geq N_1$.
    Using Lemma~\ref{Lemma Asymptotic Behaviour of Signomials}, there exists $N_2 \in \N^+$ such that $\frac{m_1}{2(\mu+1)} n^{\mu+1} \leq \frac{m_1}{\mu+1} n^{\mu+1} - \tfrac{3}{2}\lambda\mkern1.5mu m_2(s+1)n^\mu$, for all $n \geq N_2$.
    Therefore, for all $n \geq \max\{N_1,N_2\}$, we have that $\frac{m_1}{2(\mu+1)} n^{\mu+1} \leq \frac{m_1}{\mu+1} n^{\mu+1} - \lambda\mkern1.5mu m_2(s+1)(n+1)^\mu$, hence $\dim \Ker(\ad_n) \geq \frac{m_1}{2(\mu+1)} n^{\mu+1} + \sum_{k=0}^{n_0} \bigl(d(p^k) - m_1 k^\mu\bigr)$ for all $n \geq \max\{N_0,N_1,N_2\}$.
    Since $\frac{m_1}{2(\mu+1)} > 0$ and $\mu \geq 0$, it follows that $n \mapsto \dim \Ker(\ad_n)$ is unbounded, hence $L$ satisfies \eqref{Criterion}.
    Finally, Theorem~\ref{Conclusion Result} implies that Conjecture~\ref{main} holds for $L$.
\end{proof}
\end{Theorem}

As currently stated, Theorem~\ref{Theorem Polylogarithmic Growth implies Conjecture} is a weaker result than Theorem~\ref{maintheorem for N}.
However, we shall formulate a sufficiently strong version in the next section---see Corollary~\ref{Corollary Strong Version for N}.

\section{\texorpdfstring{Monoid gradings of polynomial growth}{Monoid gradings of polynomial growth}}\label{Gamma-gradings that admit Polylogarithmic Growth}

We shall now generalise \textsc{Theorem}~\ref{Theorem Polylogarithmic Growth implies Conjecture} to prove Theorem~\ref{maintheorem}.
Fix a commutative monoid $\Gamma$, with identity element $0 \in \Gamma$ and its operation written additively.
There is a canonical action of $\N$ on $\Gamma$ defined recursively via repeated addition, which we shall write as $n \cdot g$; explicitly, for any $g \in \Gamma$ and $n \in \N$, we define $0 \cdot g \coloneqq 0$ and $(n+1) \cdot g \coloneqq g + (n \cdot g)$.

Recall that a \emph{subsemigroup} of $\Gamma$ is a non-empty subset $\Lambda \subseteq \Gamma$ which is closed under addition, and a subsemigroup is a \emph{submonoid} if and only if it contains $0$.
Each element $g \in \Gamma$ naturally generates a subsemigroup $\N^+ \cdot g \coloneqq \{ n \cdot g \mid n \in \N^+\}$.
An element $g \in \Gamma$ is called \emph{periodic} if $r \cdot g = s \cdot g$ for some $r,s \in \N^+$ with $r < s$.
Following \cite[\S1.6]{CP}, if $s \in \N^+$ is minimal such that there exists $1 \leq r < s$ with $r \cdot g = s \cdot g$, then we call $r$ the \emph{index} of $g$ and $s-r$ the \emph{period} of $g$.
In particular, an element $g \in \Gamma$ is periodic of index $1$ if and only if there exists $k \in \N_{\geq 2}$ such that $k \cdot g = g$.
We denote by $\mathrm{P}_1(\Gamma)$ the set of all elements of $\Gamma$ which are periodic of index $1$.

\begin{Proposition}\label{Proposition non-potent implies finite-dimensional}
    Suppose that $L = \bigoplus_{g \in \Gamma} L_g$ is a $\Gamma$-graded Lie algebra.
    If $U(L)$ is Noetherian, then $\dim L_g < \infty$ for all $g \in \Gamma \setminus \mathrm{P}_1(\Gamma)$.
\begin{proof}
    For any subsemigroup $\Lambda \subseteq \Gamma$, we observe that $\bigoplus_{g \in \Lambda} L_g$ is a Lie subalgebra of $L$.
    Fix $g \in \Gamma \setminus \mathrm{P}_1(\Gamma)$ and suppose that $U(L)$ is Noetherian.
    We let $L' \coloneqq \sum_{h \in \N^+ \cdot g} L_h = \sum_{n \in \N^+} L_{n \cdot g}$, and note that the contrapositive of Corollary~\ref{Corollary to fflemma} implies that $U(L')$ is also Noetherian.
    Using Lemma~\ref{Lemma not finitely generated}, it follows that $L'$ is finitely generated.

    Let $\{x_1, \ldots, x_r\}$ be a (finite) generating set of $L'$ consisting of non-zero $\Gamma$-homogeneous elements.
    Then there exists a map $\nu \colon \{1,\ldots,r\} \rightarrow \N^+$ such that $x_j \in L_{\nu(j) \cdot g} \setminus 0$, for each $1 \leq j \leq r$.
    For each finite (non-empty) tuple $\mathbf{i} = (i_1,\ldots,i_s)$ of elements in $\{1,\ldots,r\}$, consider the element $x_{\mathbf{i}} \coloneqq [x_{i_1},[x_{i_2},\ldots[x_{i_{s-1}},x_{i_s}]\ldots]] \in L$.
    Then $L'$ is spanned by all such elements $x_{\mathbf{i}}$, and we observe that $\deg_{\Gamma}(x_{\mathbf{i}}) = \nu(i_1) \cdot g + \cdots + \nu(i_s) \cdot g = \bigl(\nu(i_1) + \cdots + \nu(i_s)\bigr) \cdot g$.
    
    In particular, $L_g$ is spanned by the set of all such $x_{\mathbf{i}}$ satisfying $\bigl(\nu(i_1) + \cdots + \nu(i_s)\bigr) \cdot g = g$.
    Since $g$ is not periodic of index $1$, it follows that $L_g$ is spanned by $\{x_j \mid j \in \nu^{-1}(1)\}$ and is thus finite-dimensional.
\end{proof}
\end{Proposition}

\begin{Remark}
    If $\Gamma$ is cancellative, then every periodic element is a torsion element---that is, $g \in \Gamma$ such that $n \cdot g = 0$ for some $n \in \N^+$.
    Therefore, if $\Gamma$ is cancellative and torsion-free, then the only periodic element is the identity element $0$.
    Since $\Z$ is a cancellative, torsion-free, commutative monoid, Proposition~\ref{Proposition non-potent implies finite-dimensional} generalises the first part of \cite[Lemma 6.1]{AM}.
\end{Remark} 

We can now strengthen Theorem~\ref{Theorem Polylogarithmic Growth implies Conjecture} as follows.
Explicitly, we replace the assumption that $L = \bigoplus_{n \in \N} L_n$ is finitely generated of finite type with the much less restrictive assumption that $\dim L_0 < \infty$.

\begin{Corollary}\label{Corollary Strong Version for N}
    Suppose that $L = \bigoplus_{n \in \N} L_n$ is an $\N$-graded Lie algebra with polylogarithmic growth.
    Assume that $\dim L_0 < \infty$.
    Then $L$ is finite-dimensional if and only if $U(L)$ is Noetherian, hence \emph{Conjecture~\ref{main}} holds for $L$.
\begin{proof}
    Suppose that $\dim L_n = \infty$ for some $n \in \N^+$, and thus $L$ is infinite-dimensional.
    Since the only element of $\N$ which is periodic (of index $1$) is $0$, the contrapositive of Proposition~\ref{Proposition non-potent implies finite-dimensional} implies that $U(L)$ is non-Noetherian.

    Otherwise, it follows from the assumption that $L$ is of finite type.
    If $L$ is not finitely generated, then it is again infinite-dimensional, and Lemma~\ref{Lemma not finitely generated} implies that $U(L)$ is again non-Noetherian.
    Otherwise, $L$ is finitely generated of finite type, in which case the result follows from Theorem~\ref{Theorem Polylogarithmic Growth implies Conjecture}.
\end{proof}
\end{Corollary}

We have thus proved Theorem~\ref{maintheorem for N}.
Recall that, if $L = \bigoplus_{n \in \N}L_n$ has non-zero polylogarithmic growth and $d \colon n \mapsto \dim L_n$, then $d \in \Phi$ with $d \sim \log^\mu$ for some $\mu \in \mathbb{R}_{\geq 0}$.
The following is a rephrasing of the $\mu = 0$ case, which proves Corollary~\ref{Corollary Special Case of maintheorem for N}.

\begin{Corollary}\label{Corollary mu = 0 Case}
    Suppose that $L = \bigoplus_{n\in \N} L_n$ is an $\N$-graded Lie algebra, and let $d \colon n \mapsto \dim L_n$.
\begin{itemize}
    \item[$\mathrm{(i)}$] $d \in \Phi$ with $d \sim \log^0 = 1$ if and only if there exists $d_0 \in \N^+$ such that $1 \leq \dim L_n \leq d_0$ for all sufficiently large $n \in \N$.
    \item[$\mathrm{(ii)}$] Assume that $\dim L_0 < \infty$.
    If either condition in $\mathrm{(i)}$ holds, then $L$ is infinite-dimensional and $U(L)$ is non-Noetherian.
\end{itemize}
\begin{proof}
    The first part is an easy consequence of Lemma~\ref{Lemma Examples}(iii), after which the second part follows from Corollary~\ref{Corollary Strong Version for N}.
\end{proof}
\end{Corollary}

Recall that a map $\psi \colon \N \rightarrow \Gamma$ is a \emph{monoid homomorphism} if $\psi(0) = 0$ and $\psi$ is additive; that is, $\psi(a+b) = \psi(a)+\psi(b)$, for all $a,b \in \N$.
Moreover, monoid homomorphisms are compatible with the action of $\N$, meaning that $a \cdot \psi(b) = \psi(ab)$.

We observe the following characterisation of injective monoid homomorphisms in terms of periodic elements (of index $1$) and idempotent elements.

\begin{Lemma}\label{Lemma non-injective monoid homomorphisms}
    Suppose that $\psi \colon \N \rightarrow \Gamma$ is a monoid homomorphism.
    Then the following are equivalent\textup{:}
    \begin{itemize}
        \item[$\mathrm{(1)}$] $\psi$ is not injective\textup{;}
        \item[$\mathrm{(2)}$] there exists $n \in \N^+$ such that $\psi(n) \in \mathrm{P}_1(\Gamma)$\textup{;}
        \item[$\mathrm{(3)}$] there exists $n \in \N^+$ such that $\psi(n) + \psi(n) = \psi(n)$ \textup{(}that is, $\psi(n)$ is idempotent\textup{)}.
    \end{itemize}
\begin{proof}
    First, suppose that there exists $n \in \N^+$ such that $\psi(n) \in \mathrm{P}_1(\Gamma)$.
    Then there exists $k \in \N_{\geq 2}$ such that $k \cdot \psi(n) = \psi(n)$, hence $\psi(kn) = \psi(n)$, and thus $\psi$ is not injective.
    This proves $(2 \Rightarrow 1)$, and since $(3 \Rightarrow 2)$ is immediate, it remains to be proven that $(1 \Rightarrow 3)$.
    
    Therefore, suppose that there exist integers $0 \leq a < b$ such that $\psi(a) = \psi(b)$.
    If $a = 0$, then $\psi(b) = 0$, so $b \in \N^+$ with $\psi(b) + \psi(b) = 0 = \psi(b)$.
    Otherwise $a \neq 0$, so there exists (unique) $m,j \in \N$ such that $a = m(b-a)+j$ and $0 < j \leq b-a$.
    It follows from an inductive argument, as in \cite[\S1.6]{CP}, that $\psi(a) = \psi(a) + (m+1) \cdot \psi(b-a)$.
    Since $j \leq b-a$, we have that $a \leq b - j \in \N^+$, hence $\psi(b-j) = \psi(a) + \psi(b-a-j)$.
    Combining these yields $\psi(b-j) = \psi(a) + (m+1) \cdot \psi(b-a) + \psi(b-a-j) = \psi\bigl(a+(m+1)(b-a)+b-j-a\bigr)$.
    Since $a+(m+1)(b-a)+b-j-a = 2(b-j)$, it follows that $b-j \in \N^+$ with $\psi(b-j) + \psi(b-j) = \psi\bigl(2(b-j)\bigr) = \psi(b-j)$.
\end{proof}
\end{Lemma}

We are now ready to formulate and prove Theorem~\ref{maintheorem}.
Suppose that $L = \bigoplus_{g \in \Gamma} L_g$ is a $\Gamma$-graded Lie algebra.
We say that the grading \emph{admits polylogarithmic growth} if there exists an injective monoid homomorphism $\psi \colon \N \rightarrow \Gamma$ such that the $\N$-graded Lie subalgebra $\bigoplus_{n \in \N} L_{\psi(n)}$ has non-zero polylogarithmic growth.

\begin{Theorem}\label{Theorem Final}
    Suppose that $L = \bigoplus_{g \in \Gamma} L_g$ is a $\Gamma$-graded Lie algebra whose grading admits polylogarithmic growth.
    Assume that $\dim L_0 < \infty$.
    Then $L$ is infinite-dimensional and $U(L)$ is non-Noetherian, hence \emph{Conjecture~\ref{main}} holds for $L$.
\begin{proof}
    Let $\psi \colon \N \rightarrow \Gamma$ be an injective monoid homomorphism such that $L' \coloneqq \bigoplus_{n \in \N} L_{\psi(n)}$ has non-zero polylogarithmic growth.
    Define $d(n) \coloneqq \dim(L_{\psi(n)})$, for each $n \in \N$, and recall that (by definition) $d \in \Phi$ with $d \sim \log^\mu$ for some $\mu \in \mathbb{R}_{\geq 0}$.

    If $L'$ is not finitely generated, then $L$ is infinite-dimensional, and Lemma~\ref{Lemma not finitely generated} implies that $U(L')$ is non-Noetherian.
    Then Corollary~\ref{Corollary to fflemma} implies that $U(L)$ is also non-Noetherian, so we can assume henceforth that $L'$ is finitely generated.

    Since $\psi \colon \N \rightarrow \Gamma$ is injective, Lemma~\ref{Lemma non-injective monoid homomorphisms} implies that $\psi(n) \notin \mathrm{P}_1(\Gamma)$ for all $n \in \N^+$.
    If there exists $n \in \N^+$ such that $\dim L_{\psi(n)} = \infty$, then $L$ is infinite-dimensional, and the contrapositive of Proposition~\ref{Proposition non-potent implies finite-dimensional} implies that $U(L)$ is non-Noetherian.
    Otherwise, $\dim L_{\psi(n)} < \infty$, for all $n \in \N^+$.
    Combined with the assumption that $\dim L_0 < \infty$, this implies that $L'$ is finitely generated of finite type.

    Using Proposition~\ref{Proposition two types of polylogarithmic growth}, we know that $L'$ is infinite-dimensional, hence so is $L$.
    Moreover, Theorem~\ref{Theorem Polylogarithmic Growth implies Conjecture} implies that $U(L')$ is non-Noetherian, so Corollary~\ref{Corollary to fflemma} implies that $U(L)$ is also non-Noetherian.
\end{proof}
\end{Theorem}

\section{Mathieu's approach to growth of gradings}
\label{S:Mathieu-equiv}

We close this paper by providing another family of Lie algebras for which Conjecture~\ref{main} holds, inspired by work of Mathieu \cite{Ma}.
For any function $\varphi \colon \Z \rightarrow \N$ and a finitely supported function $\alpha \colon \Z \rightarrow \N$, we define the \emph{convolution product} $(\alpha * \varphi) \colon \Z \rightarrow \N$ via $n \mapsto \sum_{m \in \Z}\alpha(m)\varphi(n-m)$.

Given any functions $\varphi, \psi \colon \N \rightarrow \N$, we extend them to functions $\Z \rightarrow \N$ by defining them to be $0$ on $\Z_{< 0}$.
We then say that $\varphi$ and $\psi$ are \emph{Mathieu-equivalent} if there exist finitely supported non-zero $\alpha,\beta \colon \Z \rightarrow \N$ such that, for all $n \in \N$, we have that $(\alpha * \varphi)(n) \geq \psi(n)$ and $(\beta * \psi)(n) \geq \varphi(n)$.
This definition is adapted from \cite[\S1.10]{Ma}.
We immediately observe that $\varphi \colon \N \rightarrow \N$ is Mathieu-equivalent to $n \mapsto \lambda\mkern1.5mu \varphi(n)$, for any $\lambda \in \N^+$.

For any $x,y \in \Z$, let $[\![x,y]\!] \coloneqq \{ n \in \Z \mid x \leq n \leq y \} = \Z_{\geq x} \medcap \Z_{\leq y}$.
For any subset $K \subseteq \Z$, let $\bm{1}_K \colon \Z \rightarrow \N$ denote the indicator function for $K$, defined to be $1$ on $K$ and $0$ elsewhere.

\begin{Proposition}\label{Proposition Mathieu-equivalent to Constant Function}
    For any function $\varphi \colon \N \rightarrow \N$, the following are equivalent\emph{:}
\begin{itemize}
    \item[$\mathrm{(1)}$] $\varphi$ is Mathieu-equivalent to the constant function $\bm{1}_{\N}$\emph{;}
    \item[$\mathrm{(2)}$] there exists a finite subset $0 \in H \subseteq \Z$ and $c \in \N^+$ such that $1 \leq \sum\limits_{m \in H} \varphi(n-m) \leq c$, for all $n \in \N$\emph{;}
    \item[$\mathrm{(3)}$] there exist constants $c,M \in \N^+$ such that $1 \leq \sum\limits_{m = -M}^M \varphi(n-m) \leq c$, for all $n \in \N$\emph{;}
    \item[$\mathrm{(4)}$] there exist constants $c,M \in \N^+$ such that $1 \leq \sum\limits_{m = -M}^0 \varphi(n-m) \leq c$, for all $n \in \N$.
\end{itemize}
\begin{proof}
    As before, we extend $\varphi$ to $\Z$ by defining it to be $0$ on $\Z_{<0}$.
    
    Suppose that $(1)$ holds, so there exist finitely supported non-zero $\alpha,\beta \colon \Z \rightarrow \N$ such that, for all $n \in \N$, we have that $(\alpha * \varphi)(n) \geq 1$ and $(\beta * \bm{1}_{\N})(n) \geq \varphi(n)$.
    Let $H \coloneqq \mathrm{supp}(\alpha) \cup \mathrm{supp}(\beta) \cup \{0\}$, which is a finite subset $H \subseteq \Z$ with $0 \in H$, and let $a \coloneqq \max(\alpha) \in \N^+$.
    Then $\sum_{m \in H} a\varphi(n-m) \geq \sum_{m \in \Z}\alpha(m)\varphi(n-m) \geq 1$, from which it follows that $\tfrac{1}{a} \leq \sum_{m \in H} \varphi(n-m)$.
    Since $0 < \tfrac{1}{a} \leq 1$, and $\sum_{m \in H} \varphi(n-m) \in \N$, we have that $1 \leq \sum_{m \in H} \varphi(n-m)$.
    Fix $M \in \N^+$ such that $H \subseteq [\![-M,M]\!]$, and observe that $1 \leq \sum_{m \in H} \varphi(n-m) \leq \sum_{m = -M}^M \varphi(n-m)$.
    Let $c \coloneqq (2M+1)\sum_{m \in H} \beta(m) \in \N^+$.
    For any $n \in \N$, we have that $\varphi(n) \leq (\beta * \bm{1}_{\N})(n) = \sum_{m \leq n} \beta(m) \leq \sum_{m \in H} \beta(m)$.
    Then, for any $n \in \N$, we have that $\sum_{m \in H} \varphi(n-m) \leq \sum_{m = -M}^M \varphi(n-m) \leq c$, which shows that both $(2)$ and $(3)$ hold.

    We observe that $(3)$ immediately implies $(2)$, so suppose that $(2)$ holds---that is, there exists a finite subset $H \subseteq \Z$ with $0 \in H$ and $c \in \N^+$ such that, for all $n \in \N$, we have that $1 \leq \sum_{m \in H} \varphi(n-m) \leq c$.
    Define $\alpha \colon \Z \rightarrow \N$ via $\alpha \coloneqq \bm{1}_{H}$, and observe that $(\alpha * \varphi)(n) = \sum_{m \in H} \varphi(n-m) \geq 1$, for all $n \in \N$.
    Define $\beta \colon \Z \rightarrow \N$ via $\beta \coloneqq c\mkern1.5mu\bm{1}_{\{0\}}$.
    Since $0 \in H$, we have that $\varphi(n) \leq \sum_{m \in H} \varphi(n-m) \leq c = (\beta * \bm{1}_{\N})(n)$, for all $n \in \N$, from which $(1)$ follows.

    We have thus far proved the equivalence of $(1)$, $(2)$, and $(3)$.
    Since $(4)$ immediately implies $(2)$, the result follows if we prove that $(3)$ implies $(4)$.
    So suppose that there exist constants $c_0,M_0 \in \N^+$ such that, for all $n \in \N$, we have that $1 \leq \sum_{m =-M_0}^{M_0} \varphi(n-m) \leq c_0$.
    Observe that $\bigl\{ n+M_0-m \mid m \in [\![-M_0,M_0]\!] \bigr\} = \bigl\{ n - m \mid m \in [\![-2M_0,0]\!] \bigr\}$, for each $n \in \N$.
    Then $n+M_0 \in \N$ implies that \[ 1 \leq \tsum[M_0]{m=-M_0} \varphi(n+M_0-m) = \tsum[0]{m=-M} \varphi(n-m) \leq c, \] where $M \coloneqq 2M_0 \in \N^+$ and $c \coloneqq c_0$, which establishes $(4)$.
\end{proof}
\end{Proposition}

We can now provide another example of when a Lie algebra satisfies Conjecture~\ref{main}, which generalises the example found in Lemma~\ref{Lemma Examples of Conjecture Holding}(1).

\begin{Theorem}\label{Theorem Mathieu}
    Suppose that $L = \bigoplus_{n \in \N}L_n$ is a finitely generated $\N$-graded Lie algebra of finite type.
    Assume that both $n \mapsto \dim(L_n)$ and $n \mapsto \dim(L_{p^n})$ are Mathieu-equivalent to $\bm{1}_{\N} \colon n \mapsto 1$.
    Then $L$ is infinite-dimensional and $U(L)$ is non-Noetherian, hence \emph{Conjecture~\ref{main}} holds for $L$.
\begin{proof}
    Using Proposition~\ref{Proposition Mathieu-equivalent to Constant Function}, there exist $c,d,M,N \in \N^+$ such that, for all $n \in \N$, we have that \[ 1 \leq \tsum[M]{m=0} \dim(L_{n+m}) \leq c ~\text{ and }~ 1 \leq \tsum[N]{m=0} \dim(L_{p^{n+m}}) \leq d. \]
    In particular, $n \mapsto \dim(L_n)$ is bounded by $c$.
    On the other hand, for any $j \in \N$, we have that $1 \leq \sum\limits_{k=j'}^{j'+N} \dim(L_{p^k})$, where $j' \coloneqq j(N+1)$.
    Thus $m_j \coloneqq j(N+1)+N \in \N$ is such that $j+1 \leq \sum\limits_{k=0}^{m_j} \dim(L_{p^k}) = \dim(A_{m_j})$, from which it follows that $m \mapsto \dim(A_m)$ is unbounded.
    Therefore, Lemma~\ref{Lemma Examples of Conjecture Holding}(2) implies that $L$ is infinite-dimensional and $U(L)$ is non-Noetherian, hence Conjecture~\ref{main} holds for $L$.
\end{proof}
\end{Theorem}

\begin{Remark}
    It is unfortunate that Theorem~\ref{Theorem Mathieu} requires conditions on both $n \mapsto \dim L_n$ and $n \mapsto \dim L_{p^n}$.
    It is for this reason that we focused our earlier results on the notion of growth appearing in Definition~\ref{Definition asymp same order}.
\end{Remark}


\begin{thebibliography}{Jan}

\bibitem[AM]{AM}
{\sc N. Andruskiewitsch and O. Mathieu}, Noetherian enveloping algebras of simple graded Lie algebras, J. Math. Soc. Japan {\bf 77} (2025), no.~4, pp. 1233--1247.

\bibitem[Bl]{Bl} {\sc P. E. Black} ``polylogarithmic'' in Dictionary of Algorithms and Data Structures [online], 2004.

\bibitem[Bo]{Bo} {\sc N. Bourbaki}, ``Elements of mathematics. Commutative algebra. Chapter I''. Reprint of the 1998 original. Springer-Verlag, Berlin, 2007.

\bibitem[CP]{CP} {\sc A.~H. Clifford and G.~B. Preston}, {\it The algebraic theory of semigroups. Vol. I}, Mathematical Surveys, No. 7, Amer. Math. Soc., Providence, RI, 1961.

\bibitem[Dix]{Dix} {\sc J. Dixmier}, ``Enveloping algebras'', volume 11 of Graduate Studies in Mathematics. American Mathematical Society, Providence, RI, 1996. Revised reprint of the 1977 translation.

\bibitem[DP]{DP} {\sc R. Duffin \& E. L. Peterson}, Geometric programming with signomials. Journal of Optimization Theory and Applications, 11, pp. 3--35, 1973.

\bibitem[Fa]{Fa} {\sc R. Farnsteiner}, Derivations and central extensions of finitely generated graded Lie algebras, J. Algebra {\bf 118} (1988), no.~1, 33--45.

\bibitem[FS]{FS} {\sc R. Farnsteiner \& H. Strade},``Modular Lie algebras and their representations'', Pure and Applied Mathematics, Monographs and Textbooks, Marcel Dekker, New York, 1988.

\bibitem[Jac]{Jac}{\sc N. Jacobson}, Abstract derivation and Lie algebras, Trans. Amer. Math. Soc. {\bf 42} (1937), no.~2, 206--224.

\bibitem[Jan]{Jan}  {\sc J. C. Jantzen}, ``Representations of Lie algebras in positive characteristic''. Representation theory of algebraic groups and quantum groups, Adv. Stud. Pure Math., 40, Math. Soc. Japan, Tokyo, pp. 175--218, 2004.

\bibitem[Ma1]{Ma} {\sc O. Mathieu}, Classification of simple graded Lie algebras of finite growth, Invent. Math. {\bf 108} (1992), no.~3, 455--519.

\bibitem[Ma2]{Ma2} \bysame, Weakly Noetherian Lie algebras and the Sierra--Walton conjecture, \href{https://arxiv.org/pdf/2605.18116}{\tt arxiv:2605.18116}, (2026).


\bibitem[Se]{Se} {\sc J.-P. Serre}, \textit{Lie Algebras and Lie Groups}, 2nd ed., Lecture Notes in Mathematics, vol.~1500, Springer-Verlag, Berlin, 1992.

\bibitem[SW]{SW} {\sc S.~J. Sierra and C.~M. Walton}, The universal enveloping algebra of the Witt algebra is not noetherian, Adv. Math. {\bf 262} (2014), 239--260; MR3228429

\bibitem[Zas]{Zas} {\sc H.~J. Zassenhaus}, The representations of Lie algebras of prime characteristic, Proc. Glasgow Math. Assoc. {\bf 2} (1954), 1--36.





\end{thebibliography}
\end{document}